\documentclass[11pt,letterpaper,reqno,oneside]{amsart}
\usepackage[margin=1in,top=1.02in,bottom=1.02in,headheight=14pt]{geometry}
\usepackage[T1]{fontenc}
\usepackage{lmodern,amssymb,mathtools,microtype,tikz}
\usepackage[hyperfootnotes=false,colorlinks=true,allcolors=teal!72!black]{hyperref}
\hypersetup{pdftitle={On the seventh Busemann--Petty problem},pdfauthor={Andriy Prymak},
 pdfsubject={Busemann--Hausdorff area of the unit sphere in a normed space},
 pdfkeywords={Busemann--Petty problems, Busemann--Hausdorff area, icosidodecahedron}}
\newtheorem{theorem}{Theorem}
\theoremstyle{plain}\newtheorem*{question}{Open question}
\newcommand{\R}{\mathbb R}
\newcommand{\area}{\mathcal A}
\newcommand{\vp}{\varphi}
\newcommand{\ip}[2]{\langle #1,#2\rangle}
\newcommand{\doi}[2]{\href{https://doi.org/#1}{#2}}
\def\HexagonID{2612.06593v1}
\newcommand{\LongNoteRef}{\ifx\HexagonID\empty
  companion manuscript prepared for \href{https://hexagonmath.org/}{Hexagon}, 2026\else
  \href{https://hexagonmath.org/\HexagonID}{Hexagon~\HexagonID}, 2026\fi}
\title{On the seventh Busemann--Petty problem}
\author{Andriy Prymak}
\address{Department of Mathematics, University of Manitoba, Winnipeg, MB, R3T 2N2, Canada}
\email{prymak@gmail.com}
\date{December 23, 2026}
\thanks{\textbf{AI disclosure.} In response to the author's questions, OpenAI's ChatGPT found the counterexample and its proof, assisted with the literature search and drafted the manuscript. The author has fully verified the mathematical content of this note and takes responsibility for it.}

\begin{document}
\begin{abstract}
Busemann and Petty asked which normed space of a given dimension has the smallest Busemann--Hausdorff area of its unit sphere. We show that in dimension three the icosidodecahedron gives a smaller area than the Euclidean ball. This disproves Conjecture~9 of Martini and Mustafaev.
\end{abstract}
\maketitle

Let $K=-K$ be a convex body in $\R^n$, $n\ge2$. Denote by $\nu(x)$ the outer unit normal to $\partial K$ at $x$, defined almost everywhere, and by $dS$ the usual surface area element. In 1956, Busemann and Petty \cite[Problem~7, pp.~91--92]{BP} asked which $K$ minimizes
\[
 J(K)=\int_{\partial K}\frac{dS(x)}{|K\cap\nu(x)^\perp|_{n-1}},
\]
where $|\cdot|_j$ denotes $j$-dimensional volume.

To see the meaning of $J$, consider the norm with unit ball $K$. The induced norm on the tangent space at $x$ has unit ball $K\cap\nu(x)^\perp$. Write $\kappa_j$ for the volume of the Euclidean unit ball $B^j$. Busemann--Hausdorff area assigns measure $\kappa_{n-1}$ to the unit ball in each tangent space. Thus the area of the unit sphere is $\area(K)=\kappa_{n-1}J(K)$. A nonsingular linear map multiplies the two areas in the integrand by the same factor. Hence $\area(E)=\area(B^n)=n\kappa_n$ for every origin-symmetric ellipsoid $E$.

Busemann and Petty \cite{BP} proved that $J(K)\le 2n$, with equality precisely for parallelotopes, and noted that the disk does not minimize $J$ in the plane. Thompson \cite{T93} gave lower bounds for $J$. He observed that $J=4$ for both the ball and the rhombic dodecahedron in $\R^3$ \cite[p.~245]{T}. He asked whether ellipsoids minimize $J$ for all sufficiently large $n$ \cite[Problem~7.4.1]{T}.

In 2004, \'Alvarez Paiva and Thompson \cite[p.~39]{APT} recorded the conjecture that $\area(K)\ge n\kappa_n$ for $n\ge3$. Martini and Mustafaev recalled it in \cite[p.~216]{MM11} and stated it as Conjecture~9 in \cite[p.~140]{MM}. Makeev and Nikanorova \cite[p.~21]{MN} also suggested that the ball minimizes $J$ for $n\ge3$. In dimension three the conjecture amounts to $J(K)\ge4$.

\begin{theorem}\label{thm:poly}
For the Archimedean icosidodecahedron $P\subset\R^3$ centered at the origin,
\[
 J(P)=5-\frac{7\sqrt5}{15}=3.9565016\ldots<4=J(B^3).
\]
\end{theorem}

To our knowledge, this is the first example of a three-dimensional normed space whose unit sphere has Busemann--Hausdorff area strictly less than $4\pi$.

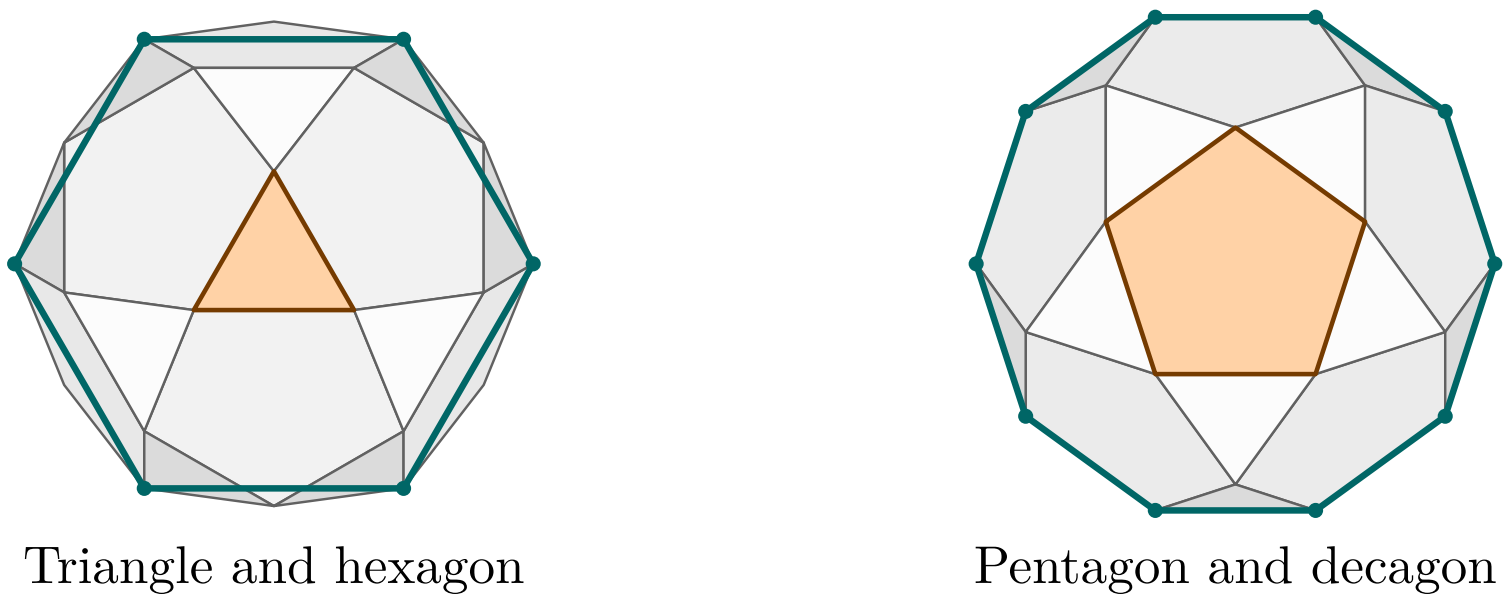
\begin{figure}[ht]
\centering
\begin{tikzpicture}[scale=1.06,line cap=round,line join=round,
 facet/.style={draw=black!62,line width=.46pt,fill=black!3},
 focus/.style={draw=orange!46!black,fill=orange!35,line width=.86pt},
 cut/.style={draw=teal!80!black,line width=1.22pt},
 dot/.style={fill=teal!80!black}]
 \begin{scope}[xshift=-3.0cm]
 \def\A{.57735027}\def\Bproj{1.32111922}\def\C{1.51152263}\def\D{1.61803399}
 \foreach \k in {0,120,240}{
  \begin{scope}[rotate=\k]
   \draw[facet,fill=black!9] (67.76124:\Bproj)--(60:\D)--(90:\C)--(120:\D)--(112.23876:\Bproj)--cycle;
   \draw[facet,fill=black!5] (90:\A)--(112.23876:\Bproj)--(150:\C)--(187.76124:\Bproj)--(210:\A)--cycle;
   \draw[facet,fill=black!1] (67.76124:\Bproj)--(112.23876:\Bproj)--(90:\A)--cycle;
   \draw[facet,fill=black!14] (112.23876:\Bproj)--(120:\D)--(150:\C)--cycle;
   \draw[facet,fill=black!14] (150:\C)--(180:\D)--(187.76124:\Bproj)--cycle;
  \end{scope}}
 \draw[focus] (90:\A)--(210:\A)--(330:\A)--cycle;
 \draw[cut] (0:\D) \foreach \k in {60,120,...,300}{--(\k:\D)} --cycle;
 \foreach \k in {0,60,...,300}{\fill[dot] (\k:\D) circle(1.34pt);}
 \node[font=\small] at (0,-1.91) {Triangle and hexagon};
 \end{scope}
 \begin{scope}[xshift=3.0cm]
 \def\A{.85065081}\def\Bproj{1.37638192}\def\D{1.61803399}
 \foreach \k in {0,72,144,216,288}{
  \begin{scope}[rotate=\k]
   \draw[facet,fill=black!8] (90:\A)--(54:\Bproj)--(72:\D)--(108:\D)--(126:\Bproj)--cycle;
   \draw[facet,fill=black!14] (36:\D)--(72:\D)--(54:\Bproj)--cycle;
   \draw[facet,fill=black!1] (18:\A)--(54:\Bproj)--(90:\A)--cycle;
  \end{scope}}
 \draw[focus] (18:\A)--(90:\A)--(162:\A)--(234:\A)--(306:\A)--cycle;
 \draw[cut] (0:\D) \foreach \k in {36,72,...,324}{--(\k:\D)} --cycle;
 \foreach \k in {0,36,...,324}{\fill[dot] (\k:\D) circle(1.34pt);}
 \node[font=\small] at (0,-1.91) {Pentagon and decagon};
 \end{scope}
\end{tikzpicture}
\caption{The shaded facets of $P$ and their parallel central sections (in bold).}
\label{fig:poly}
\end{figure}

For a polytope, $J$ is the sum over all facets of the ratio of the facet area to the area of the parallel central section. Thus we would like these sections to be large. For $P$ all vertices of each such section lie on the circumsphere (Figure~\ref{fig:poly}).

Take the convex hull of the midpoints of the edges of a regular icosahedron of edge length $2$. We obtain $P$ with $20$ equilateral triangles and $12$ regular pentagons, all of side $1$. The triangles come from the faces of the icosahedron, and the pentagons from its vertices.

\begin{proof}[Proof of Theorem~\ref{thm:poly}]
Put $\vp=(1+\sqrt5)/2$ and take the vertices of the icosahedron to be the cyclic permutations of $(0,\pm1,\pm\vp)$. The $30$ midpoints are the cyclic permutations of
\[
 (\pm\vp,0,0),\qquad \tfrac12(\pm1,\pm\vp^2,\pm\vp),
\]
with independent signs. All have Euclidean norm $\vp$. By symmetry it suffices to consider one face of each type. The last column counts the vertices $x$ on the supporting plane $\ip ax=\vp^2$.
\[
\begin{array}{c|c|c|c|c}
\text{face}&\text{normal }a&\text{values of }|\ip ax|&\#\{x:\ip ax=0\}&\#\{x:\ip ax=\vp^2\}\\ \hline
 \text{triangle}&(1,1,1)&0,1,\vp,\vp^2&6&3\\
 \text{pentagon}&(0,1,\vp)&0,\vp,\vp^2&10&5
\end{array}
\]
In each row the smallest nonzero value exceeds $|a|/2$. Thus any two vertices strictly on opposite sides of $a^\perp$ are more than $1$ apart and cannot form an edge. Hence the vertices of the section are precisely the vertices of $P$ in $a^\perp$. By central symmetry and the rotation of order $3$ or $5$ about $a$, the section is a regular hexagon or decagon, respectively.

The hexagon has side $\vp$, and the decagon has side $2\vp\sin(\pi/10)=1$. A regular $m$-gon of side $s$ has area $ms^2\cot(\pi/m)/4$. Consequently,
\[
 J(P)=\frac{20}{6\vp^2}+12\,\frac{\cot(\pi/5)}{2\cot(\pi/10)}
 =\frac{10}{3\vp^2}+\frac6{\sqrt5}=5-\frac{7\sqrt5}{15}.\qedhere
\]
\end{proof}

\begin{question}
Does $P$ minimize $J$ among all origin-symmetric convex bodies in $\R^3$?
\end{question}

The companion Hexagon note \cite{Hex} also contains this proof and studies the local minimality of $P$.


\begin{thebibliography}{99}
\setlength{\itemsep}{1.15pt}
\setlength{\parskip}{0pt}
\bibitem{APT} J.~C. \'Alvarez Paiva and A.~C. Thompson, \href{https://library.slmath.org/books/Book50/files/02AT.pdf}{Volumes on normed and Finsler spaces}, in \emph{A Sampler of Riemann--Finsler Geometry}, MSRI Publ. \textbf{50}, Cambridge Univ. Press, 2004, \doi{10.1017/9781009701280.002}{1--48}.
\bibitem{BP} H. Busemann and C.~M. Petty, \doi{10.7146/math.scand.a-10457}{Problems on convex bodies}, Math. Scand. \textbf{4} (1956), 88--94.
\bibitem{MN} V.~V. Makeev and M.~Yu. Nikanorova, \href{https://www.mathnet.ru/eng/znsl5681}{Estimating the surface area of spheres in normed spaces}, Zap. Nauchn. Sem. POMI \textbf{415} (2013), 21--23 (Russian). English translation in \doi{10.1007/s10958-016-2681-9}{J. Math. Sci. (N.Y.) \textbf{212} (2016), 531--532}.
\bibitem{MM11} H. Martini and Z. Mustafaev, \doi{10.4064/cm123-2-5}{Estimates on inner and outer radii of unit balls in normed spaces}, Colloq. Math. \textbf{123} (2011), 211--217.
\bibitem{MM} H. Martini and Z. Mustafaev, \doi{10.4064/cm127-1-10}{On unit balls and isoperimetrices in normed spaces}, Colloq. Math. \textbf{127} (2012), 133--142.
\bibitem{Hex} A. Prymak (contributor), \emph{The seventh Busemann--Petty problem and the icosidodecahedron}, \LongNoteRef.
\bibitem{T93} A.~C. Thompson, \doi{10.1007/BF01264921}{Applications of various inequalities to Minkowski geometry}, Geom. Dedicata \textbf{46} (1993), 215--231.
\bibitem{T} A.~C. Thompson, \doi{10.1017/CBO9781107325845}{\emph{Minkowski Geometry}}, Encyclopedia Math. Appl. \textbf{63}, Cambridge Univ. Press, 1996.
\end{thebibliography}
\end{document}